\documentclass[reqno, 11pt]{amsart}
\usepackage[]{amsmath, amsthm, amsfonts, verbatim, amssymb,pb-diagram, stmaryrd, wasysym,tikz}
\usepackage[normalem]{ulem}
\usepackage{tikz}
\usepackage{hyperref}
\hypersetup{
    colorlinks, 
    citecolor=red,
    filecolor=black,
    linktoc=all,     
    linkcolor=blue, 
    urlcolor=blue 
}

\usepackage{epsfig}
\begin{document}
\newtheorem {theo}{Theorem}
\newtheorem {coro}{Corollary}
\newtheorem {lemm}{Lemma}
\newtheorem {subl}{Sublemma}
\newtheorem {rem}{Remark}
\newtheorem {defi}{Definition}
\newtheorem {nota}{Notation}
\newtheorem {prop}{Proposition}
\newtheorem {conj}{Conjecture}
\newtheorem {ques}{Question}
\def\cD{{\mathcal D}}
\def\cE{{\mathcal E}}
\def\cM{{\mathcal M}}
\def\ocM{\overline{\mathcal M}}
\def\oM{\overline M}
\def\cF{\mathcal F}
\def\cH{\mathcal H}
\def\cO{\mathcal O}
\def\cG{\mathcal G}
\def\cI{{\mathcal I}}
\def\cR{{\mathcal R}}
\def\cG{{\mathcal G}}
\def\cl{{\mathcal L}}
\def\cL{{\mathcal L}}
\def\cT{{\mathcal T}}
\def\bR{{\mathbb R}}
\def\bZ{{\mathbb Z}}
\def\bQ{{\mathbb Q}}
\def\bN{{\mathbb N}}
\def\bC{{\mathbb C}}
\def\cm{{m}}
\def\ca{{a}}
\def\Alb{{\rm Alb}}
\def\cA{{\mathcal A}}
\def\cB{{\mathcal B}}
\def\cT{{\mathcal T}}
\def\cF{{\mathcal F}}
\def\cS{{\mathcal S}}
\def\cM{{\mathcal M}}
\def\cP{{\mathcal P}}
\def\cC{{\mathcal C}}
\def\cJ{\mathcal J}
\def\cX{\mathcal X}
\def\cU{\mathcal U}
\def\cY{\mathcal Y}
\def\cW{\mathcal W}
\def\cA{\mathcal A}
\def\spb{\smallpagebreak}
\def\mpb{\vskip 0.5truecm}
\def\bpb{\vskip 1truecm}
\def\wtM{\widetilde M}
\def\tM{\widetilde M}
\def\tN{\widetilde N}
\def\tC{\widetilde C}
\def\tX{\widetilde X}
\def\tY{\widetilde Y}
\def\bs{\bigskip}
\def\ms{\medskip}
\def\noi{\noindent}
\def\td{\nabla}
\def\pd{\partial}
\def\hol{$\text{hol}\,$}
\def\Log{\mbox{Log}}
\def\Log{\mbox{Log}}
\def\bP{\bf P}
\def\dxi{d x^i}
\def\dxj{d x^j}
\def\dyi{d y^i}
\def\dyj{d y^j}
\def\dzi{d z^I}
\def\dzj{d z^J}
\def\ozi{d{\overline z}^I}
\def\ozj{d{\overline z}^J}
\def\oz1{d{\overline z}^1}
\def\oz2{d{\overline z}^2}
\def\oz3{d{\overline z}^3}
\def\sI{\sqrt{-1}}
\def\hol{$\text{hol}\,$}
\def\ok{\overline k}
\def\ol{\overline l}
\def\oJ{\overline J}
\def\oT{\overline T}
\def\oS{\overline S}
\def\oV{\overline V}
\def\oW{\overline W}
\def\oI{\overline I}
\def\oK{\overline K}
\def\oL{\overline L}
\def\oj{\overline j}
\def\oi{\overline i}
\def\ok{\overline k}
\def\oz{\overline z}
\def\om{\overline mu}
\def\on{\overline nu}
\def\oa{\overline \alpha}
\def\ob{\overline \beta}
\def\of{\overline f}
\def\og{\overline \gamma}
\def\ogamma{\overline \gamma}
\def\odelta{\overline \delta}
\def\otheta{\overline \theta}
\def\ophi{\overline \phi}
\def\opd{\overline \partial}
\def\oA{\overline A} 
\def\oB{\overline B}
\def\oC{\overline C}
\def\op{\overline D}
\def\oIq1{\oI_1\cdots\oI_{q-1}}
\def\oIq2{\oI_1\cdots\oI_{q-2}}
\def\op{\overline \partial}
\def\ua{{\underline {a}}}
\def\us{{\underline {\sigma}}}
\def\Sym{{\mbox{Sym}}}
\def\bp{{\bf p}}
\def\bk{{\bf k}}
\def\obeta{\overline\beta}
\def\id{\mbox{id}}
\def\tq{\widetilde{q}}
\def\ti{\widetilde{i}}
\def\tGamma{\widetilde{\Gamma}}
\def\tV{\widetilde{V}}
\def\CM{\mbox{CM}}
\def\rank{\mbox{rank}}
\def\ocA{\overline{\cA}}
\def\hA{\widehat{\cA}}
\def\hM{\widehat{M}}
\def\tr{\mbox{Tr}}
\def\ad{\mbox{ad}}
\def\nni{\noindent}
\def\oZ{\overline Z}
\def\te{\widetilde e}
\def\IIm{\mbox{Im}}
\def\oY{\overline Y}
\def\Exp{\mbox{Exp}}
\def\ad{\mbox{ad}}
\def\Rre{\mbox{Re}}
\def\ni{\noindent}
\def\tf{\widetilde{f}}
\def\bE{\mathbb{E}}
\def\bP{\mathbb{P}}
\def\Aut{\mbox{Aut}}
\def\tS{\widetilde{S}}
\def\th{\widetilde{h}}
\def\tB{\widetilde{B}}
\def\tS{\widetilde{S}}
\def\ts{\tilde{s}}
\def\tt{\tilde{t}}
\def\tx{\tilde{x}}
\def\ty{\tilde{y}}
\def\ta{\tilde{a}}
\def\tW{\widetilde{W}}
\def\Bs{\mbox{Bs}}
\def\a{\alpha}
\def\Vol{\mbox{Vol}}
\def\Ric{\mbox{Rc}}
\def\hx{\hat{x}}
\def\hy{\hat{y}}
\def\ov{\overline v}
\def\ow{\overline w}
\def\v ol{\mbox{vol}}
\def\thick{\mbox{thick}}
\def\thin{\mbox{thin}}
\def\bv{\overline\varphi}
\def\vol{\mbox{vol}}

\noi
\title[The slope of Kodaira fibrations]  
{The slope of Kodaira fibrations}
\author[Pak Tung Ho and Sai-Kee Yeung]
{Pak Tung Ho and Sai-Kee Yeung}

\begin{abstract}  
{\it  We give some effective estimate for the slope of a Kodaira fibration away from $3$, the one corresponding to the Miyaoka-Yau inequality.  The estimates  are also   valid for a holomorphic family of smooth punctured Riemann surfaces.}
\end{abstract}


\address[]{Department of Mathematics, Tamkang University Tamsui, New Taipei City 251301, Taiwan\\
Mathematics Department, Purdue University, West Lafayette, IN  47907, USA} \email{paktungho@yahoo.com.hk,yeung@math.purdue.edu
}
\thanks{\noindent{
 }}

\noi{\it }
\maketitle

\bigskip

\begin{center}
{\bf \S1. Introduction}
\end{center}

\ms
\ni{\bf 1.1}   The purpose of this paper is to give some new estimates about the slope of a Kodaira fibration and its natural generalizations.  Here the slope of a surface $M$  is defined to be the ratio of the Chern numbers
$c_1^2(M)/c_2(M)$, cf. \cite{AP}. 

A Kodaira fibration is defined to be a smooth compact complex surface $M$
which is a connected fibration $\pi :M\rightarrow C$  over a
smooth compact Riemann surface $C$  such that $\pi$ is everywhere of maximal rank, and the
associated Kodaira-Spencer map $\rho_t :T_tC\rightarrow H^1(M_t,TM_t)$  at each point $t\in C$ is non-zero.
Let $g$ be the genus of a fiber and $b$ be the dimension of $C$.  We assume that $g, b\geqslant 2$ in this paper.
The first example of such a surface was given by Kodaira \cite{K}.  Sometimes in the literature, a Kodaira fibration is also called a Kodaira surface, Kodaira fibered surface or a Kodaira fibration surface.
Kodaira fibrations have been interesting objects of study from algebraic geometric, geometric topological and arithmetic points of view in recent years.

A natural and basic question is about the geography of Kodaira fibration. 
 It is well known that $c_1(M)>0$.  Furthermore, $M$ is a surface of general type and hence Miyaoka-Yau Inequality holds
 $$c_1(M)^2\leqslant 3c_2(M).$$
 It is furthermore observed by Liu in \cite{L} that the inequality above is a strict inequality.  On the other hand, it is well known that 
 $$c_1(M)^2> 2c_2(M),$$
by considering the self-intersection of the relative canonical line bundle, cf. identity (\ref{eq:c1sq}) of \S5. 

One would like to see if there are more precise bounds for the ratio $\frac{c_1(M)^2}{c_2(M)}$, known as the slope of the Kodaira fibration $M$.   One is particularly interested in finding a
lower bound of the discrepancy of the slope away from $3$ for Kodaira fibration given by the Miyaoka-Yau inequality, namely $\beta(M):=3-\frac{c_1(M)^2}{c_2(M)}$.
In this direction, it is known classically from the work of Atiyah, Hirzebruch and Kodaira that  there are examples of $M$ with slope $\frac{c_1(M)^2}{c_2(M)}>\frac73$.  
Catanese-Rollenske constructed in \cite{CR} examples with slope getting arbitrarily close to $\frac83$.   These give an upper bound of the discrepancy $\beta(M)$.  It is mentioned in \cite{C} and \cite{CR} that LeBrun raised the following question.

\begin{ques} [Lebrun]  \label{ques:1}

Does there exist $\epsilon>0$ such that 
$$\frac{c_1(M)^2}{c_2(M)}<3-\epsilon$$
for all Kodaira fibrations $M$?
\end{ques}

Equivalently, the problem asks whether $\beta(M)$ away from $0$.  One may ask a corresponding question for a family punctured Riemann surfaces.
The goal of this paper is to give some affirmative answers to such questions.

\ms
\ni{\bf 1.2}  We recall the results in this direction obtained in [Y].
\begin{theo} \label{thm:y1}
(a) Let $\pi :M\rightarrow C$ be a Kodaira fibration.  Let $\tau_s$ be the injectivity radius of a fiber $M_s$ at $s\in C$ with respect to
$\pi$.  Let $\tau_o=\sup_{s\in C}\tau_s$.   Let $\a(\tau)=\frac{9}{2^{15}(g-1)^3}(\log(\frac{1+\tau}{1-\tau}))^6$. 
Then we have the estimates $\beta(M)\geqslant \frac{\alpha(\tau_o)}{1+\alpha(\tau_o)}$, or equivalently,
\begin{equation}\label{eq:main1}
\frac{c_1(M)^2}{c_2(M)}<2+\frac1{1+\alpha(\tau_o)}.
\end{equation}
(b) We have the estimates $\beta(M)\geqslant \frac{\Lambda_g}{1+\Lambda_g}$, or equivalently,
\begin{equation}\label{eq:main2}
\frac{c_1(M)^2}{c_2(M)}<2+\frac1{1+\Lambda_g},
\end{equation}
where $\Lambda_g>0$ is a constant depending only on the genus $g$ of the fiber and is independent of $M$.  In other words, it depends only on the Euler number of $M$. 
\end{theo}

In \cite{Ye}, we reduce the   theorem to a problem of estimating Weil-Petersson metric from above by the Teichm\"uller metric up to a constant multiple, which is in turn reduced to giving a lower bound of $L^2$-norm of a holomorphic  quadratic differential by its $L^1$-norm up to a constant multiple.  This method is generalized in this paper to give an affirmative answer to the question of Lebrun and more generally to a family of punctured Riemann surfaces in an effective way.

\ms
\ni{\bf 1.3}  Here is the first main result in this paper.
\begin{theo}  \label{thm:main}
Let $\pi :M\rightarrow C$ be a Kodaira fibration.  Then we have the estimates $\beta(M)\geqslant \frac{\Lambda}{1+\Lambda}$
for some constant $\Lambda>0$, or equivalently,
\begin{equation}\label{eq:main2}
\frac{c_1(M)^2}{c_2(M)}<3-\lambda
\end{equation}
where $\lambda>0$ is a constant. 
\end{theo}

\ni{\bf Remark} More precisely, we may take $\lambda\leqslant \frac{\kappa}{1+\kappa}$ and $\kappa=2\min(\frac{\pi^3s^6}{8100|B|^3}, \frac{49\pi s^6}{(64\ln8)^2|B|},0.145)$, 
where $s$ can be chosen to be $|B|=\frac{4\pi s^2}{1-s^2}$ and $s=\frac{e^{1/4}-1}{e^{1/4}+1}$.  In particular, we can choose $\lambda\geqslant 3.2\times 10^{-7}$.

\ms
\ni{\bf 1.4}  The method applies to fibers which are quasi-projective Riemann surfaces. Let $\pi:M\rightarrow C$ be a fibration of smooth projective algebraic surface over a compact Riemann surface 
$C$.  Denote by $K_{M|C}$ be the relative canonical line bundle.   Assume that $D=D_1+\cdots+D_n$ is a set of disjoint divisors. 
\begin{theo}  \label{thm:main2}  (a). In the setting above, let $s$ be the number of singular fibers.  Then, for $\lambda$ as defined in Theorem \ref{thm:main},  there holds
 \begin{equation}\label{eq:main2a}
 (K_{M|C}+D)^2< (1-\lambda )(2g-2+n)(2b-2+s).
 \end{equation}

\ni(b).
Suppose that $\pi :M\rightarrow C$ is a Kodaira fibration so that $s=0$.   Then
 \begin{equation}\label{eq:main2b}
 \frac{c_1(K_M+D)^2}{c_2(K_M+D)}<3-\lambda.
 \end{equation}
\end{theo}

\ms
\ni{\bf 1.5}   We remark that the value of $\lambda$ in Theorem \ref{thm:main} and Theorem \ref{thm:main2} is  far from optimal.
Moreover, in the definition of $\kappa$ above, the last entry $0.145$ is much larger than the first two entries $\frac{\pi^3s^6}{8100|B|^3}$ and $\frac{49\pi s^6}{(64\ln8)^2|B|}$.  Hence the value of $\kappa$ is essentially decided by the thick part.

\ms
\ni{\bf 1.6} The results and approach of \cite{Ye} and   parts of this paper were presented by the second author in Academia Sinica in Taipei on Dec 2, 2026.  The second author thanks Julie Wang for her kind invitation.

\bs
\begin{center}
{\bf \S2. Preliminaries}
\end{center}
\bs
\ni{\bf 2.1}  Denote by $\cT_g$ the Teichm\"uller space of compact Riemann surfaces of genus $g$. Let $g_T$ be the Teichm\"uller metric on a Teichm\"uller space $\cT_g$.  This is a Finsler metric.
Let $g_{WP}$ be the Weil-Petersson metric on $\cT_g$.  This is an incomplete K\"ahler metric.
Let $v\in T_s\cT_g$ for $s\in \cT_g$.   Assume that $s$ represents a marked Riemann surface $M_s$.  Then $v$ is represented by a harmonic Beltrami differential on $M_s$.
On the other hand, the cotangent bundle $T^*_s\cT_g$ is represented by the space of holomorphic quadratic differentials 
$\Gamma(M_s,\Omega^{\otimes 2})=\Gamma(M_s,K_{M_s})$.  Let $\varphi\in \Gamma(M_s,\Omega^{\otimes 2})$.  The metrics $g_T$ and $g_{WP}$ induce corresponding ones on $T^*_s\cT_g$.


We define
\begin{eqnarray}
&\Vert \varphi \Vert_{g_T}&=\int_{M_s}|\varphi|_{g_H}dv_{g_H},\label{eqn:norm1}\\
&\Vert \varphi \Vert_{ g_{WP}}&=\int_{M_s}|\varphi|^2_{g_H}dv_{g_H}, \label{eqn:norm2}
\end{eqnarray}
where $g_H$ denotes the hyperbolic metric on $M_s$.
Note that $g_T$ is actually independent of $g_H$ in the integral, by the conformal property of the integrand.  

\bs
\ni{\bf 2.2} Denote by $g_K$ the Kobayashi metric on $\cT_g$, which is a Finsler metric defined for a tangent vector $v\in T_x\cT_g$
 by 
 
\begin{eqnarray*}
\sqrt{g_K(M,v)}&=&\inf\{\frac1r\vert\exists f:B_r^1\rightarrow \cT_g \mbox{ holomorphic}, 
f(0)=x, f'(0)=v\}.
\end{eqnarray*}

We can still define the notion of holomorphic sectional curvature in the case of a Finsler metric (cf. \cite{Won}, \cite{AP}, \cite{WY}).
It follows from \cite{AP} that
\begin{lemm}  (a).(\cite{AP})\label{lemm:ap}
On $\cT_g$, we have 
$$K^{hol}_{g_K}=-4.$$
(b) (\cite{Ro}) \label{lemm:roy}
On $\cT_g$, we have 
$$g_T=g_K.$$
\end{lemm}

\bs
\ni{\bf 2.3}  Denote by $\cM_g$ the moduli space of Riemann surfaces of genus $g\geqslant 2$.  One key fact we need is the following result of Wolpert.
\begin{lemm} (\cite{Wol}) \label{lemm:wol}
Let $s\in \cM_g$ and $M_s$ be the Riemann surface represented by $s$.
\begin{equation}\label{eq:rel}
\frac1{2\pi^2}\omega_{WP}|_s=\int_{M_s}c_1^2(K_{M_s}).
\end{equation}
\end{lemm}

\bs
\ni{\bf 2.4}  We refer the reader to {\bf 2.1} of \cite{Ye} for notions and normalizations used in \cite{Ye}.
Let $M$ be a Riemann surface of genus $g\geqslant 2$.  From the uniformization theorem, we may write 
$M=\Delta/\Gamma$ as a quotient of unit disk $\Delta$, where $\Gamma$ is the associated lattice.
Let $g_H$ be the Poincar\'e metric, with associated K\"ahler form given by 
\begin{eqnarray}  \label{eq:vol}
\omega_{H}&=&\frac{4\sqrt{-1}dw\wedge d\ow}{(1-|w|^2) ^2}\ \ \ \mbox{ on $\Delta$}\nonumber.
\end{eqnarray}
On $\Delta$, the Euclidean distance $r(x)=d_o(0,x)=|x|$ is related to $\rho(x)=d_{g_H}(0,x)$ by
 \begin{equation}\label{eq:lg}
\rho=\log\frac{1+r}{1-r}.
 \end{equation}
Hence if $r<\frac12$,
\begin{eqnarray}\label{eq:cf}
0&\leqslant&\rho-2r\leqslant 2\sum_{k=1}^\infty\frac{r^{2k+1}}{2k+1}  \nonumber\\
&\leqslant&\frac{2r^3}3\sum_{k=0}^\infty r^{2k}=\frac{2r^3}{3(1-r^4)}\leqslant \frac4{45}<\frac1{10}.
 \end{eqnarray}
 Hence for all practical purpose of presentation in this paper, we may regard  $\rho=2r$ up to a constant $\epsilon<\frac1{10}$ once we assume that $r$ or $\rho$ is sufficiently small
 and write
 \begin{equation}\label{eq:cf2}
\rho=_\epsilon2r.
\end{equation}
We also denote by $\Delta_r$ 
the Euclidean ball of radius $r$ and $B_\rho$ the hyperbolic geodesic ball of radius $\rho$ in $M$.  

\bs
\begin{center}
{\bf \S3. Local estimates}
\end{center}

\bs
\ni{\bf 3.1} Let $\varphi\in \Gamma(M,\Omega^{\otimes 2})$.  Write $\varphi=\psi dz^2$.  Let $F=|\varphi|_{g_H}$
where $g_H$ is the hyperbolic metric on $M$.  Let $B=\{z:|z|<s\}$.  Let $\bar F=\frac{\int_B Fdv}{\int_B dv}$
where $dv$ is the volume form with respect to $g_H$, and $f=\frac{F}{\bar F}$.
Let $|B|=\frac{4\pi s^2}{1-s^2}$ and $t=\frac s2$.

 \begin{lemm} \label{lemm:A}
 Assume that $f(a)<\frac18$ for some $|a|<t$.
 Then
\begin{equation}\label{eq:L2L4a0}
\int_B(F-\bar F)^2dv\geqslant \kappa_1 {\bar F}^2 |B|,
\end{equation}
where $\kappa_1=\frac{\pi^3s^6}{8100|B|^3}$.
\end{lemm}
\ni{\bf Proof}  Since $|a|\leqslant s/2\leqslant 1/2$, we have
$$\frac4{(1-|a|^2)^2}\leqslant \frac4{(1-|s/2|^2)^2}\leqslant \frac{64}9.$$
Hence
\begin{equation}\label{eqn:est1}
|\varphi|_{g_H}= F(a) \frac4{(1-|a|^2)^2}<\frac{64}9 f(a)\bar F\leqslant \frac89\bar F.
\end{equation}
Let $\delta=\frac{\pi s^3}{80|B|}=\frac{s(1-s^2)}{320}\leqslant s/4$.
Suppose $|z-a|\leqslant \delta$.   Let $L_{az}$ be the segment between $a$ and $z$. 
Since $|z|\leqslant |a|+\delta\leqslant \frac{s}{2}+\frac{s}{4}=\frac{3s}{4}$, 
we have 
$L_{az}\subset \{|w|\leqslant \frac{3s}4\}$. In particular, $B_\delta(a)\subseteq B$. 
Let $R=s-|z|$.  Then $R\geqslant s-\frac s4-|a|\geqslant \frac s4$.

From Cauchy estimate, for $\rho<R$,
$$\rho^2|\psi'(z)|\leqslant \frac1{2\pi}\int_0^{2\pi}|\psi(z+\rho e^{i\theta}|\rho d\theta.$$
Integrating over $[0,R]$ for $\rho$, we get
\begin{equation}\label{eqn:est2}
|\psi'(z)|\leqslant \frac3{2\pi R^3} I \leqslant  \frac{96}{\pi s^3} I,
\end{equation}
where $I= \int_B|\varphi|_{g_H}dv$.
It follows from \eqref{eqn:est1} and \eqref{eqn:est2}
that
\begin{eqnarray*}
F(z)&=&|\psi(z)|\frac{(1-|z|^2)^2}4\leqslant \frac{|\psi(z)|}4\leqslant \frac{|\psi(a)|}4+\frac{24 I\delta}{\pi s^3}
\leqslant \frac29\bar F+\frac{24 I\delta}{\pi s^3}\\
&=&\frac29\bar F+\frac{24 I}{\pi s^3}\cdot \frac{\pi s^3}{80|B|}=\frac29\bar F+    \frac3{10}\bar F\leqslant \frac59\bar F.
\end{eqnarray*}
Hence $\bar F-F(z)\geqslant \frac49\bar F$, which implies after integrating over $B_\delta(a)$ that 
\begin{equation}\label{eqn:est3}
\int_B(F-\bar F)^2\geqslant 
\int_{B_\delta(a)}(F-\bar F)^2
\geqslant \frac{16}{81}(\bar F)^2(4\pi\delta^2)=\kappa_1(\bar F)^2|B|,
\end{equation}
where $\kappa_1=\frac{64\pi}{81|B|}\delta^2=\frac{\pi^3s^6}{8100|B|^3}$.

\ms
\ni{\bf 3.2}  We recall the classical Jensen's formula.  Let $h$ be a  smooth function.  Denote
$$\cA_r(h)=\frac1{2\pi}\int_0^{2\pi} h(re^{i\theta})d\theta.$$

\begin{lemm} [Jensen Formula] \label{lemm:Jensen}
Let $0\leqslant \rho_1<\rho_2<s$.  Assume that there is no zero of $F$ on $\pd B_r(0)$.  Let $F=|\varphi|_{g_H}$.  Then
\begin{equation}\label{eqn:jensen}
\cA_{\rho}(F)=\log F(0)+2\log(1-\rho^2).
\end{equation}
\end{lemm}

\ni{\bf Proof} More generally, the classical Jensen formula gives
\begin{equation}\label{eqn:jensen1}
\cA_{\rho_2}(F)-\cA_{\rho_1}(F)=\sum_{|a|<\rho_2}k_a\log\frac{\rho_2}{\max(|a|,\rho_1)}-2\log\frac{1-\rho_1^2}{1-\rho_2^2}.
\end{equation}
It suffices for us to 
let $\rho_1=\rho$ and $\rho_2=0$ in \eqref{eqn:jensen1}.
\qed

\bs
\ni{\bf 3.3}
 \begin{lemm} \label{lemm:B}
 Assume that $f(a)\geqslant \frac18$ for $|a|<t$.
Then 
\begin{equation}\label{eq:L2L4a1}
\int_B(F-\bar F)^2dv\geqslant \kappa_2 {\bar F}^2 |B|,
\end{equation}
where  $\kappa_2=\frac{49\pi}{(64\ln8)^2|B|}s^6$.
\end{lemm}

\ni{\bf Proof} Denote by $\nu_1, \nu_2$ the uniform measure on $B_{t/\sqrt{2}}(0)$ and $B_{t}(0)-B_{t/\sqrt{2}}(0)$ correspondingly, that is,
$$d\nu_1=\frac2{\pi t^2}{\bf 1}_{|z|<t/\sqrt2}dA, \ \ \  d\nu_2=\frac2{\pi t^2}{\bf 1}_{t/\sqrt2<|z|<t}dA,$$
where $dA$ is the Euclidean area element.  Integrating \eqref{eqn:jensen} over $\rho$, we get
\begin{equation}\label{eqn:first}
\begin{split}
\int\log f d\nu_i&=\log F(0)-\log\bar F+2 \bE_i[\log(1-\rho^2)].
\end{split}
\end{equation}  
Let $\eta:=\int\log f d\nu_1-\int\log f d\nu_2$.
Subtracting \eqref{eqn:first} for $i=1,2$, we get
\begin{eqnarray*}
\eta&=&2 \bE_2[-\log(1-\rho^2)]-2 \bE_1[-\log(1-\rho^2)]\\
&=&\frac2{t^2}\left(\int_{t^2/2}^{t^2}(-\log(1-\rho^2)) d\rho-\int_0^{t^2/2}(-\log(1-\rho^2))d\rho\right)\\
&=&\frac2{t^2}\left(\int_0^{t^2/2}\left(-\log(1-(\rho^2+\frac{t^2}2))-(-\log(1-\rho^2))\right)d\rho\right).
\end{eqnarray*}
It follows from the Mean Value Theorem
that there exists $\xi\in (\rho^2,\rho^2+t^2/2)$ for each $0\leqslant\rho\leqslant t^2/2$ such that 
\begin{equation}\label{eqn:first1}
\left(-\log(1-(\rho^2+\frac{t^2}2))-(-\log(1-\rho^2))\right)=\frac1{1-\xi}\frac{t^2}2\geqslant \frac{t^2}2.
\end{equation}
It follows that we have the following lower bound of $\eta$:
\begin{equation}\label{eqn:first3}
t^2\leqslant \eta.
\end{equation}
From direct computations, for $x\geqslant 1/8$, we have
\begin{equation}\label{eqn:first4}
\log x\leqslant \frac{8\ln8}7|x-1|.
\end{equation}
Hence we also the have the upper bound from definition of $\eta$,
\begin{equation}\label{eqn:first5}
\eta\leqslant \frac{8\ln8}7\int|f-1|d(\nu_1+\nu_2)= \frac{8\ln8}7\cdot \frac2{\pi t^2}
\left(\int_{|z|<t}|f-1|dv\right),
\end{equation}
noting that $\nu_1+\nu_2$ has density $\frac2{\pi t^2}$.  From the Cauchy-Schwarz inequality, we have
\begin{equation}\label{eqn:first6}
\eta\leqslant \frac{8\ln8}7\cdot \frac1{\sqrt{\pi}t}
\left(\int_{|z|<t}(f-1)^2dv\right)^{1/2}.
\end{equation}
From \eqref{eqn:first4} and \eqref{eqn:first6}, we conclude that
\begin{equation}\label{eqn:first6}
\int_{|z|<t}(f-1)^2dv\geqslant \frac{49\pi}{64(\ln8)^2}t^6=\frac{49\pi}{(64\ln8)^2}s^6,
\end{equation}
which is translated into
\begin{equation}\label{eqn:first7}
\int_{|z|<t}(F-\bar F)^2dv\geqslant \frac{49\pi}{(64\ln8)^2|B|}s^6|B|(\bar F)^2=\kappa_2|B|(\bar F)^2,
\end{equation}
where $\kappa_2=\frac{49\pi}{(64\ln8)^2|B|}s^6$.
\qed

\bs
\ni{\bf 3.4}  \begin{lemm} \label{lemm:D}
We have 
\begin{equation}\label{eq:L2L4a3}
\int_B(F-\bar F)^2dv\geqslant \kappa_3 {\bar F}^2 |B|,
\end{equation}
where $\kappa_3=\min(\frac{\pi^3s^6}{8100|B|^3}, \frac{49\pi s^6}{(64\ln8)^2|B|})$.
\end{lemm}

\ni{\bf Proof} This follows from Lemmas \ref{lemm:A} and \ref{lemm:B}.
\qed

\bs
\begin{center}
{\bf \S4. Estimates on the thick part}
\end{center}

\bs
\ni{\bf 4.1} We recall the following well-known fact.
\begin{lemm} \label{lemm:mean}
Let $B(z)=B_r(z)$ be the Euclidean ball of radius $r$ centered at $z$.  Let $\bar F_z=\frac1{|B(z)|}\int_{B(z)}Fdv$ be the average of $F$ over $B(z)$.  
 Then
\begin{equation}\label{eq:m2}
\sup_{c\in B}\int_B(F-c)^2\geqslant \int_B(F-\bar F_z)^2,
\end{equation}
and equality holds if and only if $c=\bar F_z$.
\end{lemm}

\ni{\bf Proof} We compute 
\begin{eqnarray*}
\int_{B(z)}(F-c)^2&=&\int_{B(z)}\left((F-\bar F_z)+(\bar F_z-c)\right)^2\\
&=&\int_{B(z)}(F-\bar F_z)^2+2(\bar F_z-c)\int_{B(z)}(F-\bar F_z)+|B(z)|(\bar F_z-c)^2 \\
&=&\int_{B(z)}(F-\bar F_z)^2+|B(z)|(\bar F_z-c)^2 \\
&\geqslant&\int_{B(z)}(F-\bar F_z)^2.
\end{eqnarray*}
Clearly equality above holds only if $c=\bar F_z$.
\qed

\bs
\ni{\bf 4.2}  \begin{lemm} \label{lemm:C}
Let $\varphi\in \Gamma(X,\Omega^{\otimes 2})$ be a holomorphic quadratic differential on a Riemann surface $X$.  Assume that the injectivity radius of $X$ is at least $s$.
Then
\begin{equation}\label{eq:L2L4a}
\int_X\int_X(|\varphi(x)|_{g_H}-|\varphi(y)|_{g_H})^2dv_xdv_y\geqslant \kappa_0\Vert \varphi\Vert^2_{1},
\end{equation}
where $\kappa_0=2\min(\frac{\pi^3s^6}{8100|B|^3}, \frac{49\pi s^6}{(64\ln8)^2|B|})$.  Moreover,
 \begin{equation}\label{eq:L2L4n0}
\Vert \varphi\Vert^2_{2}\geqslant \frac{1+\kappa_0}{4\pi(g-1)}\Vert \varphi\Vert^2_{1}.
\end{equation}
\end{lemm}

\ni{\bf Proof} Let $V=4\pi(g-1)$, $F=|\varphi|_{g_H}$, $A=\int_XF dv$, and $m=A/V$. 
It follows from the Gauss-Bonnet Theorem that 
$\int_Xdv=-2\pi(2-2g)=4\pi(g-1)$, i.e.,
$V=\int_Xdv$. Then
\begin{eqnarray*}
&&\int_X\int_X(F(x)-F(y))^2dv_xdv_y\\
&=&2V\int_XF^2-2A^2\\
&=&2V\int_X(F- m)^2\\
&=&\frac{2V}{|B|}\int_X\int_{B(y)}(F(x)-m)^2dv_xdv_y \ \ \ \ \ \    \mbox{(from Fubini Theorem)}\\
&\geqslant&\frac{2V}{|B|}\int_X\int_{B(y)}(F(x)-\bar F_y)^2dv_xdv_y \ \ \ \ \ \    \mbox{(from Lemma \ref{lemm:mean})}\\
&\geqslant&\frac{2V\kappa_3}{|B||B|}\int_X\left(\int_{B(y)}F(x)dv_x\right)^2dv_y \ \ \ \ \ \ \ \  \mbox{(from Lemma \ref{lemm:D})}\\
&\geqslant&\frac{2\kappa_3}{|B|^2}\left(\int_X\int_{B(y)}F(x)dv_xdv_y \right)^2\ \ \ \ \ \ \ \  \mbox{(from Cauchy-Schwarz inequality)}\\
&\geqslant&\frac{2\kappa_3}{|B|^2}\left(\int_X\left(\int_{C}\b1_{d(x,y)<s}F(x)dv_x\right)dv_y \right)^2\ \ \ \ \ \ \ \ \mbox{(in terms of hyperbolic metric)} \\
&\geqslant&\frac{2\kappa_3}{|B|^2}\left(\int_X\left(\int_{C}\b1_{d(x,y)<s}F(x)dv_y\right)dv_x \right)^2\ \ \ \ \ \ \ \  \\
&\geqslant&\frac{2\kappa_3}{|B|^2}\left(\int_XF(x)|B|dv_x \right)^2\ \ \ \ \ \ \ \  \\
&\geqslant&2\kappa_3\left(\int_XF(x)dv_x\right)^2.\ \ \ \ \ \ \ \  \\
\end{eqnarray*}
 Hence \eqref{eq:L2L4a} holds for $2\kappa_3=2\min(\frac{\pi^3s^6}{8100|B|^3}, \frac{49\pi s^6}{(64\ln8)^2|B|})
 $.  
 
 By definition, we have
\begin{eqnarray}\label{eq:diff}
V_X\Vert \varphi\Vert^2_{2}-\Vert \varphi\Vert^2_{1}&=&(\int_X1dv_y)(\int_X|\varphi(x)|_{g}^2dv_x)-(\int_X|\varphi(x)|_{g}dv_x)(\int_X|\varphi(y)|_{g}dv_y)\nonumber\\
&=&\frac12\int_X\int_X(|\varphi(x)|_g-|\varphi(y)|_g)^2dv_xdv_y,
\end{eqnarray}
where the volume $V_X=4\pi(g-1)$.
Hence equation \eqref{eq:L2L4n0} is valid.
\qed

\bs
\begin{center}
{\bf \S5. Estimates on thin part}
\end{center}

\bs
\ni{\bf 5.1} It is known that the Margulis constant for hyperbolic plane is
$\epsilon=2\sinh^{-1}(\frac{2\cos(2\pi/7)-1}{8\cos(\pi/7)+7})>0.26$.  We choose $\delta=1/4<\epsilon$.  Let $s=\frac{e^{1/4}-1}{e^{1/4}+1}$.

Let $\pi:M\rightarrow C$ be a Kodaira fibration.   Denote by $M_t$ the fiber at of  $\pi$ at $t\in C$.  Let $v\in T_tC$ be a non-trivial holomorphic tangent of $C$ at $t$.  The Kodaira-Spencer class $\rho(v)$ is represented by harmonic Beltrami differential
$\Xi$, which is non-trivial from definition of a Kodaira fibration.   

 Let $0\neq\Psi\in \cH=\Gamma(M_t, S^2(\Omega_{M_t}))$ be the dual of $\Xi$ with respect to the hyperbolic metric on $M:=M_t$.  After normalization, we may assume that 

\begin{equation}\label{eq:lin}
\Vert \Psi\Vert=1.
\end{equation}

Recall the thick-thin decomposition  \eqref{eq:thick-thin2} that $M=M_{\geqslant\delta}\cup(\cup_{i=1}^mC_{\delta,i})$ explained in \S3.   Here we let $\delta$ to be the Margulis constant as mentioned earlier.  Note that $M_{\geqslant\delta}$ is non-empty, since $M$ is connected.

If $M=M_{\geqslant\delta}$ so that there is no collars, we 
have $\tau(x)\geqslant \delta$ for all $x\in X$ and we are done from Theorem 1.

Otherwise, assume that $\cup_{i=1}^mC_{\delta,i}$ is non-trivial with $1\leqslant m\leqslant 3g-3$ (the upper bound follows from \cite{DM}).


\bs
\ni{\bf 5.2} In the notation of {\bf A4}, $\cH=W\oplus W^\perp$.  Here $W$ is the set of holomorphic one forms $\Phi$ which vanish in the constant term in the expansion 
of a thin collar $C_i$.   Let $\Phi_i$, where  $1\leqslant i\leqslant m$, be an orthonormal basis of $W^\perp$, and $\Phi_i$, where $m+1\leqslant i\leqslant 3g-3$, be   an orthonormal basis of $W$.
 The main result of this section is the following:
 \begin{prop}\label{prop:m-est}
 Let $\phi$ be a holomorphic $2$-form on $M_t$ representing a unit cotangent vector in $T^*_tC$.  Then 
 \begin{equation}\label{eq:L2L4nt}
 \Vert \phi \Vert^2_{1}\geqslant \frac{1+\kappa}{4\pi(g-1)}\Vert \phi\Vert^2_{2}
\end{equation}
where $\kappa=2\min(\frac{\pi^3s^6}{8100|B|^3}, \frac{49\pi s^6}{(64\ln8)^2|B|},0.145)$.
 \end{prop}

 \ni{\bf Remark} (i) To have some numerical value of $\kappa_0$, we choose $s=\frac{e^{1/4}-1}{e^{1/4}+1}$.  $|B|=\frac{4\pi s^2}{1-s^2}$.\\
 (ii) The proposition is equivalent to the dual form 
 \begin{equation}\label{eq:L2L4n}
\Vert \xi\Vert^2_{2}\geqslant \frac{1+\kappa}{4\pi(g-1)}\Vert \xi\Vert^2_{1}
\end{equation}
for harmonic Beltrami differential $\xi$ representing a tangent vector in the deformation family associated with the Kodaira surface.

To prove  \eqref{eq:L2L4nt}, we consider the dual form \eqref{eq:L2L4n}.
For this problem,
we consider the expansion
\begin{equation}\label{eq:lin}
\phi=\sum_{i=1}^{3g-3}a_i\Phi_i
\end{equation}
for some constants $a_i\in \bC$. From \eqref{eq:lin}, we conclude that
\begin{equation}\label{eq:norm2}
\sum_{i=1}^{3g-3}|a_i|^2=1.
\end{equation}

Let $\phi_1=\sum_{i=1}^m a_i\Phi_i$ and $\phi_2=\sum_{i=m+1}^{3g-3}a_i\Phi_i$.
We separate into two cases:\\
(a). $\sum_{i=m+1}^{3g-3}|a_i|^2\geqslant \frac12,$ and \\
(b). $\sum_{i=m+1}^{3g-3}|a_i|^2< \frac12$. 

\bs
\ni{\bf 5.3} Consider first the Case (a).  In this case, $|\phi_2|\geqslant \frac1{\sqrt{2}}$.  Let $x\in M_{\geqslant\delta}.$  Then from Lemma \ref{lemm:C}, we conclude
that 
\begin{equation}\label{eq:L2L4z1}
\Vert \phi_2\Vert^2_{2}\geqslant \frac{1+\kappa_0}{4\pi(g-1)}\Vert \phi_2\Vert^2_{1}.
\end{equation}
It follows that
\begin{equation}\label{eq:L2L4z1}
\Vert \phi\Vert^2_{2}\geqslant \frac{1+\kappa_0}{16\pi(g-1)}\Vert \phi\Vert^2_{1}.
\end{equation}

\bs
\ni{\bf 5.4} Consider now the Case (b).  In this case, we have  $\sum_{i=1}^{m}|a_i|^2\geqslant \frac12.$  This is essentially illustrated by the case that $|a_1|\geqslant \frac12$.  (The other cases are similar).
Recall that $C_1$ is the thin collar defined in {\bf A4}.
In this case, we estimate \eqref{eq:L2L4a} for $x\in C_1$ and $y\in B_{\delta}(z)\subset M_{\geqslant\delta}$ for some $z\in M_{\geqslant\delta}$:
\begin{eqnarray*}\label{eq:b1}
&&\int_X\int_X(|\varphi(x)|_{g_H}-|\varphi(y)|_{g_H})^2dv_xdv_y\\
&\geqslant&\int_{x\in C_1}\int_{y\in M_{\geqslant\delta}} (|\varphi(x)|_{g_H}-|\varphi(y)|_{g_H})^2dv_xdv_y \\
&\geqslant&\int_{x\in C_1}\int_{y\in B(z)}\left( |\varphi(x)|^2_{g_H}+|\varphi(y)|^2_{g_H}-(\frac12 |\varphi(x)|^2_{g_H} +2 |\varphi(y)|^2_{g_H})\right)dv_xdv_y \\
&=&\int_{x\in C_1}\int_{y\in B(z)}\left( \frac12|\varphi(x)|^2_{g_H}-|\varphi(y)|^2_{g_H}\right)dv_xdv_y \\
&=&\frac12\Vert \varphi\Vert^2_{C_1}-(A_5\delta^{-2}\ell_1^{3/2})^2\vol(C_1)\vol(B_r(z)) \ \ \ \  \mbox{from \eqref{eq:u-5}}\\
&=&\frac{1-A_1\ell_1^3}2-(A_5\delta^{-2}\ell_1^{3/2})^2|B| \ \ \ \   \mbox{from \eqref{eq:u-2}}\\
&=&2\kappa_1\Vert\varphi_1\Vert_1^2,
\end{eqnarray*}
where 
\begin{equation}\label{eq:L2L4n10}
2\kappa_1=\frac{1-A_1\ell_1^3}2-(A_5\delta^{-2}\ell_1^{3/2})^2|B|.  
\end{equation}
With the specific constants given in Lemma \ref{lemm:uniform}, we have
$$2\kappa_1\ge\ \Big(1-\frac{\ell_1^3}{24}\Big)^2-0.056\,\ell_1^3\ \ge\ 0.29$$
for every $\ell_1<2\epsilon_0=2\sinh^{-1}(1)$.

Note also that $\Vert\varphi_1\Vert=1$.
It follows that 
\begin{equation}\label{eq:L2L4n1}
\Vert \varphi\Vert^2_{2}\geqslant \frac{1+\kappa_1}{4\pi(g-1)}\Vert \varphi\Vert^2_{1}.
\end{equation}

Apply now Lemma \ref{lemm:uniform} from the Appendix, we see that the estimate in \eqref{eq:L2L4n} is true as well.

\bs
\ni{\bf 5.5} {\bf Proof of Proposition \ref{prop:m-est}}  This follows from the answers in Cases (a) and (b), where $\kappa=\min(\kappa_0,\kappa_1)$.
\qed

\begin{coro}\label{cor1}
$\omega_{T}\geqslant  \frac{1+\kappa}{4\pi(g-1)}\omega_{WP}.$
\end{coro}

\ni{\bf Proof}  This follows from Proposition \ref{prop:m-est} and definitions in \eqref{eqn:norm1} and \eqref{eqn:norm2}.
\qed

\bs
\begin{center}
{\bf \S6. Compact fibers}
\end{center}

\bs
\ni{\bf 6.1} \ni{\bf Proof of Theorem \ref{thm:main}}

Denote by $\omega_{M/C}$ the relative dualizing sheaf of $\pi:M\rightarrow C$.  Recall that a fiber of $\pi$ has genus $g\geqslant 2$ and the genus of $C$ is $b\geqslant 2$.
From definition of Chern classes, we have
$$c_1(M)=c_1(M|C)+\pi^*(c_1(C)).$$
Hence from direct computation,
\begin{equation}\label{eq:c1sq}
c_1^2(M)=\omega_{M|C}^2+8(g-1)(b-1).
\end{equation}
Note that $c_2(M)=4(g-1)(b-1)$.

Let $i:(C,g_{H})\rightarrow (\cM_g,g_T)$ be the morphism arising from the universal properties of the moduli space.

 We also denote $\omega_T$ the $(1,1)$ current given by $\omega_T(v,\bar v)=\Vert v\Vert_T^2$, where $v\in T_sC$ is a holomorphic  tangent vector.
 
Since we have a smooth fibration, we know that
\begin{equation}
\omega_{M|C}^2=\int_Mc_1(K_{M/C})^2=\int_{s\in C}\int_{M_s}c_1(K_s)^2ds.
\end{equation}
Then, using \cite{Wol}, we obtain

\begin{eqnarray} \label{eq:est}
\omega_{M|C}^2&=&\frac1{2\pi^2}\int_{s\in C}\omega_{WP}|_s \ \ \ \mbox{from (\ref{eq:rel})}\nonumber\\
&\leqslant &\frac1{2\pi^2}\frac1{(1+\kappa)} (4\pi(g-1))  \int_{C}\omega_{T}  \ \ \ \mbox{from Corollary \ref{cor1}}\nonumber\\
&\leqslant &\frac1{2\pi^2}\frac1{4(1+\kappa)} (4\pi(g-1))  \int_{C}\omega_{H} \ \ \ \mbox{from (\ref{eq:cf})}\nonumber\\
&=&\frac1{2\pi^2}\frac1{4(1+\kappa)} (4\pi(g-1))  (8\pi(b-1)) \nonumber\\
&=&\frac4{1+\kappa} (g-1)(b-1)
\nonumber\\
&=&\frac1{1+\kappa}c_2(M).
\end{eqnarray}

It follows from (\ref{eq:c1sq}) and (\ref{eq:est}) that 
\begin{equation}\label{eq:c1c2}
c_1^2(M)\leqslant \left(2+\frac1{1+\kappa}\right)c_2(M).
\end{equation}

Let us now estimate $\kappa$ numerically.
Recall that $\kappa_0=2\min(\frac{\pi^3s^6}{8100|B|^3}, \frac{49\pi s^6}{(64\ln8)^2|B|})$,
where $s$ can be chosen to be $s=\frac{e^{1/4}-1}{e^{1/4}+1}$ and $|B|=\frac{4\pi s^2}{1-s^2}$.
 

Direct computation gives $\kappa_0>8.24\cdot 10^{-7}$ and $\kappa=\kappa_0$.  Hence
$$\frac{c^2_1}{c_2}\leqslant 2+\frac1{1+\kappa_0}\leqslant 3-\lambda,$$
 where
$\lambda\geqslant 8.2\cdot 10^{-7}$.

This  concludes the proof of Theorem 1.
\qed

\bs
\begin{center}
{\bf \S7. Non-compact fibers}
\end{center}

\bs
\ni{\bf 7.1}  Since the proof is similar to the one in the proof of Theorem \ref{thm:main}, we will be brief but mention the main point in this section.

In this section, we consider the setting that $\pi:M\rightarrow C$ be a smooth fibration with no singular fibers, where $C$ is a compact or quasi-projective Riemann surface, and $M_t$ is a Riemann surface of genus $g$ with $n$ punctures.

\bs
\ni{\bf 7.2}  
We have the following result parallel to Proposition \ref{prop:m-est}, which has some independent interests.

 \begin{prop}\label{prop:m-est-n}
 Let $\phi$ be a holomorphic $2$-form on $M_t$ representing a unit cotangent vector in $T^*_tC$.  Then 
 \begin{equation}\label{eq:L2L4n-n}
 \Vert \phi \Vert^2_{1}\geqslant \frac{1+\kappa_0}{2\pi(2g-2+n)}\Vert \phi\Vert^2_{2}
\end{equation}
where $\kappa_0=2\min(\frac{\pi^3s^6}{8100|B|^3}, \frac{49\pi s^6}{(64\ln8)^2|B|})$.
 \end{prop}

\ni{\bf Proof}  For Riemann surface $M$ with punctures, we write $M=\oM-D$, where $D$ is a divisor given by $x_1,\dots,x_n$, a set of $n$ distinct points.   A cotangent vector of a deformation family of a Riemann surface $M_t$, $t\in \Delta$, with $M=M_0$, is given by an element in $\Gamma(\oM, \omega_{\oM}(\log D))$, corresponding to $L^2$ holomorphic quadratic differentials on $M$.
Note that it is known that the thick-thin decomposition or collar theorem holds even for punctured Riemann surfaces, corresponding to contracting the small geodesic in the collar to have length $0$ in the collar.  The results of section {\bf 3} applies to $L^2$-holomorphic forms, cf. \cite[Remark 2.12]{GR}.  The volume of a fiber with respect to the hyperbolic metric, which is a punctured Riemann surface, is $2g-2+n$ in this case.  The arguments in sections {\bf 5} and {\bf 6} then apply verbetim.
\qed

\bs
\ni{\bf 7.2} 
{\bf Proof of Theorem \ref{thm:main2}}

 Consider (a).  Let $E$ be the finite set of points on $C$ so that $\pi|_{\pi^{-1}(C^o)}$ is a smooth fibration with smooth fibers, where $C^o=C-E$.  Equip $C^o$ with the hyperbolic metric.  
 Denote by $c_1(M_s, g_H)$ the Chern form of a smooth fiber $M_s$ with respect to the hyperbolic metric $H$ on $M_s$.
 Then as in the case of compact fiber, the formula in \eqref{eq:rel} applies from the work of (5.3) in \cite{TZ}.  Since the differential form $c_1(M_s, g_H)$ involves extends to $M$ in the sense of good metric of Mumford
 cf. \cite[Lemma 1.2]{L}, we get
\begin{equation} \label{eq:est-n0}
\omega_{M|C}^2=\int_{C^o}c_1(M_s, g_H)^2 ds.
\end{equation}

The argument
 as in \eqref{eq:est} implies that  
\begin{equation} \label{eq:est-n2}
\int_{C^o}c_1(M_s, g_H)^2 ds\leqslant \frac1{1+\kappa_0}c_2(M_o).
\end{equation}

It follows from definition that
\begin{equation} \label{eq:est-n3}
c_1(K_M+D)^2=c_1(K(\log D))^2=\omega_{M|C}^2.
\end{equation}

Hence
\begin{equation} \label{eq:est-n}
c_1(K_M+D)^2=\int_{C^o}c_1(M_s, g_H)^2 ds\leqslant \frac1{1+\kappa_0}(2g-2+n)(2b-2+s),
\end{equation}
which is (a).  

\ms
For (b), it suffices for us to observe that $c_2(K_M+D)=(2g-2+n)(2b-2)$, since $s=0$ in this case.

\qed

\bs
\begin{center}
{\bf A. Appendix: Thick-Thin decomposition}
\end{center}

\bs
\ni{\bf A1}  We collect in this section some facts in the proof of our results related to the thick-thin decomposition or collar theorem, which is more or less known and was used in \cite{Ye}.  
We restate here with further details to make the paper more self contained.

Let $\epsilon>0$ be a small positive number corresponding to Margulis constant, cf. \cite{B}, \cite{DPRS}.  In this paper, we follow the setting of \cite{RT}.   We will specify $\epsilon$ later.   Let $\gamma$ be a geodesic of length
$\ell(\gamma)<\epsilon$.  Let $C_\gamma$ be tubular neighbood of $\gamma$  known as collar with width $w_\gamma$  to be specified later.
It is known from Mumford's compactness result in \cite{Mu} or the Deligne-Mumford compactification in \cite{DM} that
there are only a finite number of such geodesics $\gamma_i$, $i=1,\dots, m$ with $m\leqslant 3g-3$, so that 
\begin{equation}\label{eq:thick-thin}
M=M^o\cup(\cup_{i=1}^m C_i)
\end{equation}
as a disjoint union.  The above decomposition is known-as a thick-thin decomposition of $M$, where $M^o$ is the thick part on which every point has injectivity radius bounded
from below by $\epsilon$.

\bs
\ni{\bf A2}  
We recall the following result stated in  \cite{RT}, Lemma A1, and \cite{Ra}.

\begin{lemm}
[Keen-Randol]  Let $0<\ell<2\sinh^{-1}1$.  Let $\gamma$ be a geodesic of length $\ell$.   We can choose a neighborhood around $\gamma$ to be a collar $C_\gamma$ isometric to the cylinder
\begin{equation}\label{eq:collar}
C(\ell):=(-A(\ell),A(\ell))\times S^1
\end{equation}
endowed with the Riemannian metric $\rho^2(s)(s^2+d\theta^2)$, where
\begin{eqnarray}\label{eq:collar1}
\rho(s)&=&\frac{\ell}{2\pi\cos(\frac{\ell s}{2\pi})} \label{eq:collar1a},\\
 A(\ell)&=&\frac{2\pi}\ell\left(\frac{\pi}2-\tan^{-1}(\sinh(\frac\ell2))\right), \label{eq:collar1b}
\end{eqnarray}
with $\gamma$ corresponding to $\{(0,\theta)|\theta\in S^1\}\subset C(\ell)$.  The hyperbolic width $w=w(\ell)$ between two ends of $C(\ell)$ satisfies
\begin{equation}\label{eq:collar2}
\sinh(\ell/2)\sinh(w/2)=1.
\end{equation}
\end{lemm}

We now choose 
\begin{equation} \label{eq:Marg}
\epsilon=(2-\lambda)\sinh^{-1}(1)
\end{equation}
 and $\lambda<1$ a fixed 
small positive number.  This serves as a Margulis constant in the sense that the 
 the collars $C(\ell)$ are disjoint.

\bs
\ni{\bf A3} For convenience of notation, we say an expression $f=o(h)$ if $\lim_{h\rightarrow0}\frac fh=0$.  Similarly $f=O(h)$ if there is a constant $c>0$ such that
$\frac1c h\leqslant f\leqslant ch$.

Let 
\begin{equation} \label{eq:delta}
\delta\in (0,\sinh^{-1}(1))
\end{equation}
be a fixed number.
 Let $C_{\delta}(\ell)\subset C(\ell)$ be the collar defined by 
\begin{equation}\label{eq:collar-d}
C_\delta(\ell):=(-A_{\delta}(\ell),A_{\delta}(\ell))\times S^1
\end{equation}
with 
\begin{equation}\label{eq:collar1-d}
A_{\delta}(\ell)=\left\{
\begin{array}{ll}
\frac{2\pi}\ell\left(\frac\pi2-\sin^{-1}(\frac{\sinh(\frac\ell2)}{\sinh\delta})\right),& \mbox{for $\delta\geqslant \frac\ell2$}\\
0,&  \mbox{for $\delta<\frac\ell2$}
\end{array}
\right.
\end{equation}

Note that from construction, $C_\delta(\ell)$ is the $\delta$-thin part of $C(\ell)$, cf. \cite{RT} p.181.   Using these collars, we obtain a thick-thin decomposition of the surface $M$:
\begin{equation}\label{eq:thick-thin2}
M=M_{\geqslant\delta}\cup (\cup_{i=1}^m C_{\delta}(\ell_i))
\end{equation}
where $M_{\geqslant\delta}=\{x\in M|\tau(x)\geqslant \delta\}$ is the thick part, and the thin part is $M_{<\delta}=\cup_{i=1}^m C_{\delta.i}$ with $C_{\delta,i}:=C_\delta(\ell_i)$.

Following the setting in \cite{RT}, we have
\begin{lemm}
(a).  Suppose that $\delta>\ell/2$.  Then there exists $C_1>0$ such that 
\begin{equation}\label{eq:collar-w}
\frac\pi\delta-C_1\leqslant A(\ell)-A_{\delta}(\ell) \leqslant\frac{\pi^2}{2\delta}.
\end{equation}
(b). The volume of the collars are given by
\begin{eqnarray}
\vol(C(\ell))&= &4+o(\ell),  \label{eq:volcol1}\\
\vol(C_\delta(\ell))&\leqslant& (4+o(\ell))\sinh(\delta).  \label{eq:volcol2}
\end{eqnarray}
\end{lemm}

\ni{\bf Proof} (a) follows directly from Prop A.2. of  \cite{RT}. 

\ms
 For (b), direct computation as in \cite{RT} shows that
\begin{eqnarray}\label{eq:collar1aa}
\vol(C(\ell))&=&\int_{C(\ell)}\rho^2ds d\theta=\frac{\ell^2}{2\pi}\int_{-A(\ell)}^{A(\ell)}\cos^{-2}(\frac{\ell s}{2\pi})ds\nonumber \\
&=&2\ell\tan(\frac{\ell A(\ell)}{2\pi})=2\ell\cdot\frac1{\sinh(\ell/2)}=4+o(\ell),
\end{eqnarray}
where we have used (\ref{eq:collar1a}) and (\ref{eq:collar1b}). 
Similarly, using (\ref{eq:collar1-d}), we have
\begin{eqnarray}\label{eq:collar1ab}
\vol(C_\delta(\ell))&=&2\ell\tan(\frac{\ell A_{\delta}(\ell)}{2\pi})=2\ell\cdot\frac{\sinh(\delta)}{\sinh(\ell/2)}=(4+o(\ell))\sinh(\delta).
\end{eqnarray}
This proves the assertion. 
\qed

\bs
\ni{\bf A4}  Denote by $\cH=\Gamma(M,S^2\Omega)$ the space of holomorphic quadratic differentials on $M$.  We recall a choice of basis of
$\cH$ in \cite{RT} and \cite{GR}.
 Let $\gamma_i$, $i=1,\dots, m$ be the set of geodesics on $M$ with $\ell_i:=\ell(\gamma_i)<2\epsilon.$
For each $\Phi\in \cH$, there is a Fourier expansion on $C_i:=C(\ell_i)$
\begin{equation}\label{eq:fourier}
\Phi=\sum_{n=-\infty}^{\infty}b_n(\Phi,C_i)e^{n(s+\sqrt{-1}\theta)} dz^2, \  \mbox{ where $b_n(\Phi,C_i)\in \bC, z=s+\sqrt{-1}\theta$}.
\end{equation}

In the notation of \cite{GR}  p. 480, we let
\begin{equation}\label{eq:W}
W:=\{\Phi\in\cH|b_0(\Phi,C_j)dz^2=0, 1\leqslant j\leqslant m\}.
\end{equation}

Denote by $W^\perp$ the orthogonal complement of $W$ in $\cH$ with respect to the $L^2$ metric on $M$.
Let $\Phi^i$, $i=1,\dots, m$ be the unique basis of $W^\perp$ so that
\begin{equation}\label{eq:base}
\left\{\begin{array}{ccl}
b_0(\Phi^j,C_i)&=&0 \ \ \mbox{for $i\neq j$}, \\
 b_0(\Phi^i,C_i)&\in& \bR^+, \\
 \Vert\Phi^i\Vert_{L^2(M,g)}&=&1.
\end{array}
\right.
\end{equation}

\bs
\ni{\bf A5}   We state the technical result that we need.

Let $M$ be a complete hyperbolic surface of finite area, of genus $g$ with
$n$ punctures, $2g-2+n>0$, and denote its hyperbolic metric by $g_H$. Let
$\mathcal{H}$ be the space of holomorphic quadratic differentials on $M$ with
finite $L^2(M,g_H)$ norm.  This is the same as the space of holomorphic quadratic differentials
with at most simple poles at the
punctures. Let $\epsilon_0:=\operatorname{arcsinh}(1)$, let $\gamma_i$,
$i=1,\dots,m$, be the simple closed geodesics on $M$ with
$\ell_i:=\ell(\gamma_i)<2\epsilon_0$, with collars $C_i$, let
$P_1,\dots,P_n$ be the cusp neighbourhoods bounded by the horocycles of
length $2$, and let $W$ be as defined in \eqref{eq:W}.
For $\delta>0$ we write $M_{<\delta}$ and $M_{\geqslant\delta}$ for the sets
of points of $M$ at which the injectivity radius of $g_H$ is less than
$\delta$, respectively at least $\delta$.

\begin{lemm}[\cite{GR},\cite{RT}, \cite{Ri}, \cite{Wol1}]\label{lemm:uniform}
Let $M$, $g_H$, $\mathcal{H}$, $\epsilon_0=\operatorname{arcsinh}(1)$,
$\gamma_1,\dots,\gamma_m$, $P_1,\dots,P_n$ and $W$ be as above, where
$C_i$ denotes the standard collar around $\gamma_i$,
\[
C_i=\{p\in M:\ \operatorname{dist}_{g_H}(p,\gamma_i)<w_i/2\},\qquad
\sinh\frac{w_i}{2}\,\sinh\frac{\ell_i}{2}=1,\qquad \ell_i<2\epsilon_0 ,
\]
so that the collars $C_i$ and the cusp neighbourhoods $P_i$ are pairwise
disjoint and contain the $\epsilon_0$-thin part of $M$. Let
\[
A_1=\tfrac1{24},\quad A_2=21,\quad A_3=22,\quad A_4=\tfrac1{12},\quad
A_5=1.8,\quad A_6=1.27,\quad \delta_0=\tfrac12 .
\]
Then the following hold, with all constants independent of the genus $g$
and the number of punctures $n$.

\medskip\noindent
(a). $\dim_{\mathbb{C}}W^\perp=m$, and the unique basis $\Phi^j$,
$j=1,\dots,m$, of $W^\perp$ with $\Vert\Phi^j\Vert_{L^2(M,g_H)}=1$,
$b_0(\Phi^j,C_i)=0$ for $i\neq j$ and $b_0(\Phi^j,C_j)\in\mathbb{R}^+$
satisfies
\begin{eqnarray*}
A_5\,\ell_j^{3/2}&\geqslant&\Vert\Phi^j\Vert_{L^\infty(M-C_j,g_H)}
  +\Vert\Phi^j-b_0(\Phi^j,C_j)dz^2\Vert_{L^\infty(C_j,g_H)}, \label{eq:u-1}\\
1&\geqslant&\Vert b_0(\Phi^j,C_j)dz^2\Vert_{L^2(C_j,g_H)}
  \geqslant 1-A_1\ell_j^3, \label{eq:u-2}\\
A_4(\ell_i\ell_j)^{3/2}&\geqslant&|\langle\Phi^i,\Phi^j\rangle_{L^2(M,g_H)}|,
  \qquad i\neq j, \label{eq:u-3}\\
A_5\,\ell_j^{-1/2}&\geqslant&\Vert\Phi^j\Vert_{L^\infty(M,g_H)}, \label{eq:u-4}\\
A_5\,\delta^{-2}\ell_j^{3/2}&\geqslant&\Vert\Phi^j\Vert_{L^\infty(M_{\geqslant\delta},g_H)}
  \qquad\text{for all }\delta\in(0,\epsilon_0], \label{eq:u-5}\\
A_6\,\ell_j^{3/2}&\geqslant&\Vert\Phi^j\Vert_{L^\infty(M_{\geqslant\epsilon_0},g_H)}.
  \label{eq:u-6}
\end{eqnarray*}

\noindent
(b). For every $\Phi\in W$ and every $\delta\in(0,\delta_0]$,
\begin{equation}\label{eq:u-7}
\Vert\Phi\Vert_{L^\infty(M_{<\delta},g_H)}
  \leqslant A_3\,\delta^{-2}e^{-\pi/\delta}\,\Vert\Phi\Vert_{L^2(M,g_H)} .
\end{equation}
In particular \eqref{eq:u-7} holds with right-hand side
$A_3\delta^{-2}e^{-\pi/\delta}$ for every element $\Phi^k$,
$k=m+1,\dots,3g-3+n$, of an orthonormal basis of $W$. Here $M_{<\delta}$ is
the full $\delta$-thin part, which is contained in
$\bigcup_{j\leqslant m}C_j\cup\bigcup_{i\leqslant n}P_i$.

\medskip\noindent
(c). Every $\Phi\in\mathcal{H}$ has no principal part in the cusps, and for
every $\delta\in(0,\delta_0]$,
\begin{equation}\label{eq:u-8}
\Vert\Phi\Vert_{L^\infty\left(\bigcup_{i=1}^n(P_i\cap M_{<\delta}),g_H\right)}
  \leqslant A_2\,\delta^{-2}e^{-\pi/\delta}\,\Vert\Phi\Vert_{L^2(M,g_H)} .
\end{equation}
\end{lemm}

\bs
Since the argument is essentially known in the literature, we just give a few remarks.
In the case that $n=0$, the lemma is essentially contained  in 
\cite[Lemma 2.1]{GR} and \cite[Lemma 4.1, 4.5]{RT}) \label{lemm:form}.   For constants involved to be independent of $g$,
we  use estimates of \cite[Theorem 3.11]{Wol1} or \cite{Ri}.   Thick-thin decomposition for finite volume Riemann surfaces is also well-known, cf. \cite{Hu}.  The generalization of the lemma
to 
the cases of $n>0$   follows from the a similar discussions, using the result of \cite{GR}, \cite{RT}) together with \cite{Wol} and \cite{Ri}.  We leave the details to the reader.    The constants here  are not sharp and have been verified by AI.


\bs


\begin{thebibliography}{99} 

\bibitem{AP} Abate, M., Patrizio, G.,
Isometries of the Teichm\"uller metric.
Ann. Scuola Norm. Sup. Pisa Cl. Sci. (4) 26 (1998), no. 3, 437-452.



\bibitem{B} Buser, P., Geometry and Spectra of Compact Riemann Surfaces, Progr. Math., vol. 106, Birkh\"auser, Boston, MA, 1992. 


\bibitem{C} Catanese, F., 
Kodaira fibrations and beyond: methods for moduli theory.  Jpn. J. Math. 12 (2017), no. 2, 91-174.


\bibitem{CR} Catanese, F., Rollenske, S., Double Kodaira fibrations, J. Reine Angew. Math. 628 (2009), 205-233. 




\bibitem{DM} Deligne, P., Mumford, D., The irreducibility of the space of curves of given genus, Publ. Math. Inst. Hautes.
\'Etudes
Sci. 36 (1969), 75-109.


\bibitem{DPRS} Dodziuk, J., Pignataro, T., Randol, B., and Sullivan, D., Estimating small eigenvalues of Riemann surfaces, The Legacy of Sonya Kovalevskaya (Cambridge, Mass., and Amherst, Mass., 1985), Contemp. Math., vol. 64, Amer. Math. Soc., Providence, RI, 1987, pp. 93-121.  



\bibitem{GR} Gro{\ss}e, N., Rupflin, M.,  Holomorphic quadratic differentials dual to Fenchel-Nielsen coordinates,
Ann. Global Anal. Geom. 55 (2019), no. 3, 479-507.


\bibitem{H} H\"ormander, L., An introduction to complex analysis in several variables, Second revised edition. North-Holland Mathematical Library, Vol. 7. North-Holland Publishing Co., Amsterdam-London; American Elsevier Publishing Co., Inc., New York, 1973.

\bibitem{Hu} Hummel, C., Gromov's Compactness Theorem for Pseudo-holomorphic Curves, Progress in Mathematics, Volume 151, Birkh\"auser Basel, 1997.
%


\ni \bibitem{K}  Kodaira, K., A certain type of irregular algebraic surfaces, J. Anal. Math.
19 (1967), 207-215.


\bibitem{L} Liu, K., Geometric height inequalities, Math. Res. Lett. 3 (1996), 693-702.


\bibitem{Mc} McMullen, C. T., The moduli space of Riemann surfaces is K\"ahler hyperbolic, Ann. of Math.
151 (2000), 327--357.



\bibitem{Mo} Mok, N., Metric rigidity theorems on Hermitian locally symmetric manifolds. Series in Pure Mathematics, vol. 6. World Scientific Publishing Co., Inc., Teaneck (1989).



\bibitem{Mu} Mumford, D., A remark on Mahler's compactness theorem, Proc. A.M.S. 28 (1971), 289-294.


\bibitem{Ra} Randol, B., Cylinders in Riemann surfaces. Comment. Math. Helv. 54 (1979), 1-5.

\bibitem{Ri} Riera, G., A formula for the Weil-Petersson product of quadratic differentials, J. Anal. Math. 95 (2005), 105-120.


\bibitem{Ro} Royden, H., Intrinsic Metrics on Teichm\"uller space. Proc. Int. Cong. Math, 2, 217-221 (1974).


\bibitem{RT} Rupflin, M., Topping, P.M., Teichm\"uller harmonic map flow into nonpositively curved targets,  J. Differential Geom. 108 (2018),
no. 1, 135-184 



\bibitem{TY} To, W.-K., Yeung, S.-K., K\"ahler metrics of negative holomorphic bisectional curvature on Kodaira surfaces,
Bull. Lond. Math. Soc. 43 (2011), no. 3, 507-512.


\bibitem{TZ} Takhtajan, L., Zograf, P., A local index theorem for families of
$\op$-operators
on punctured Riemann surfaces and a new K\"ahler metric on their moduli
spaces, Commun. Math. Phys. 137 (1991), 399-426.

\bibitem{Wol} Wolpert, S., Chern forms and the Riemann tensor for the moduli space
of curves, Invent. Math. 85 (1986), 119-145.

\bibitem{Wol1} Wolpert, S., Behavior of geodesic-length functions on Teichm\"uller space,  J. Differential Geom. 79 (2008), 277-334.

\bibitem{Won} Wong, B.,  On the holomorphic curvature of some intrinsic metrics,
Proc. Amer. Math. Soc. 65 (1977), no. 1, 57-61.


\bibitem{WY}
Wong, K.-K.,  Yeung, S.-K.,
Quasi-projective manifolds uniformized by Carath\'eodory hyperbolic manifolds and hyperbolicity of their subvarieties, IMRN
2024, no. 2, 1771-1800.


\bibitem{Wu} Wu, H., A remark on holomorphic sectional curvature, Indiana Univ. Math. J. 22 (1972/73),
1103-1108.

%


\bibitem{Ya} Yamada, A.,  On Marden's universal constant of Fuchsian groups. II. J. Analyse Math. 41
(1982), 234-248.


\bibitem{Ye} Yeung, S.-K., The slope of Kodaira fibrations, preprint, submitted 2025.



\end{thebibliography}
\end{document}